\documentclass[11pt,reqno]{amsart}
\usepackage[T1]{fontenc}
\usepackage{lmodern,amsmath,amssymb,mathtools}
\usepackage[margin=1.05in]{geometry}
\usepackage[hidelinks]{hyperref}
\newtheorem*{theoremA}{Theorem A}
\newtheorem*{theoremB}{Theorem B}
\newtheorem*{theoremC}{Theorem C}
\newtheorem{lemma}{Lemma}[section]
\newtheorem{corollary}[lemma]{Corollary}
\newcommand{\K}{\mathbb K}
\newcommand{\N}{\mathbb N}
\newcommand{\R}{\mathbb R}
\newcommand{\norm}[1]{\lVert#1\rVert}
\title[Critical summing inclusions]{Critical summing inclusions and Figiel's problem}
\author{Diana Serrano Rodr\'iguez}
\address{Departamento de Matem\'aticas, Universidad Nacional de Colombia, Bogot\'a, 111321, Colombia}
\email{diserranor@unal.edu.co}
\date{December 27, 2026}
\begin{document}
\begin{abstract}
For $1<u<v<2$ we determine, up to constants, the summing norms of the canonical inclusions $\ell_u^m\to\ell_v^m$ at and near Bennett's critical exponents, with the defining inequality restricted to $n$ vectors. At the critical exponents the order of growth is $(\log(1+\min\{m,n\}))^{2/v-1/u}$. In particular, a sequence of testing lengths recovers the full critical norm uniformly in the dimension if and only if it is bounded below by a positive power of that dimension. Near the critical point we determine, on the summing side of the boundary, the transition from the finite to the full norm, and on the other side the growth of the restricted norms in the number of test vectors when the dimension is at least a constant times that number.
\end{abstract}
\maketitle

\section{Introduction}
For $1\le u\le v<\infty$, let $I_{u,v}:\ell_u\to\ell_v$ be the canonical inclusion and $I_{u,v}^{[m]}:\ell_u^m\to\ell_v^m$ its finite-dimensional counterpart, where $\N$ is the set of positive integers and $m\in\N$. Here, for $1\le p<\infty$, $\ell_p$ denotes the usual space of $p$-summable scalar sequences with norm $\norm{x}_p=(\sum_j|x_j|^p)^{1/p}$, and $\ell_p^m$ is the subspace of sequences supported on the first $m$ coordinates. We work over either scalar field $\K=\R$ or $\mathbb C$ and use $p'$ for the conjugate of $p$ when $1<p<\infty$.

Let $T:X\to Y$ be a bounded linear operator between Banach spaces. For $1\le s\le r<\infty$ and $n\in\N$, let $\pi_{r,s}^{(n)}(T)$ be the least $C$ for which
\begin{equation}\label{def}
 \left(\sum_{i=1}^n\norm{Tx_i}^{r}\right)^{1/r}
 \le C\sup_{x^*\in B_{X^*}}
 \left(\sum_{i=1}^n|x^*(x_i)|^s\right)^{1/s}
\end{equation}
whenever $x_1,\ldots,x_n\in X$. The supremum on the right is denoted by $w_s(x_1,\ldots,x_n)$, where $B_{X^*}$ is the closed unit ball of the dual space. A shorter family may be padded with zeros. Recall that $T$ is absolutely $(r,s)$-summing if $\pi_{r,s}(T):=\sup_{n\ge1}\pi_{r,s}^{(n)}(T)<\infty$ (see \cite{DJT,Pietsch}).

The summing properties of the inclusions between sequence spaces were studied by Bennett \cite{Ben73} and Carl \cite{Carl}. If $1\le u\le v<\infty$, the least exponent $t$ for which $I_{u,v}$ is absolutely $(t,1)$-summing is given by
\[
 1/t=1/u-1/\min\{v,2\}+1/2.
\]
Defant, Masty\l o and Michels \cite{DMM} extended the Bennett--Carl theory to symmetric sequence spaces. For applications to mixed-norm inequalities for multilinear forms, see \cite{NST,RS}.

In 1977 Bennett \cite[Conjecture 7.5]{Ben} conjectured that, for $1<u<v<2$, the inclusion $I_{u,v}$ is not absolutely $(r_0,s_0)$-summing, where
\begin{equation}\label{critical}
 \frac1{r_0}=\frac1{s_0}+\frac1u-1,
 \qquad \frac{s_0}{2r_0}=\frac1u-\frac1v.
\end{equation}
Pellegrino and Teixeira \cite[Theorem A]{PT} proved this conjecture and obtained in \cite[Corollary 2.2]{PT} a lower bound of order $(\log m)^{1/2+1/v-1/u}$ for the summing norms of the finite-dimensional inclusions. Coordinate truncation shows that
\[
 \pi_{r,s}^{(n)}(I_{u,v})=\sup_m\pi_{r,s}^{(n)}(I_{u,v}^{[m]}),
 \qquad \pi_{r,s}(I_{u,v})=\sup_m\pi_{r,s}(I_{u,v}^{[m]}).
\]
Indeed, truncation does not increase the weak $s$-norm and the image of each vector converges in $\ell_v$.

Throughout the paper fix $1<u<v<2$ and put
\[
 \Delta=\frac1u-\frac1v,\qquad
 \theta_0=2\Delta,\qquad \eta=\frac2v-\frac1u.
\]
The critical relations give $s_0=u'(1-\theta_0)$ and $r_0=s_0/\theta_0$. Since $0<\theta_0<1$ and $s_0-2=u'(2/v-1)>0$, we have $2<s_0<u'$, $s_0<r_0$ and $\eta>0$. For nonnegative quantities we write $A\lesssim B$ if $A\le CB$ for some constant $C$ depending only on $u,v$, $A\gtrsim B$ if $B\lesssim A$, and $A\asymp B$ if both estimates hold. Additional dependence is indicated by subscripts. All logarithms are natural unless a base is specified.

\begin{theoremA}
For all $m\in\N$,
\begin{equation}\label{SR}
 \pi_{r_0,s_0}(I_{u,v}^{[m]})\asymp (\log(m+1))^\eta.
\end{equation}
\end{theoremA}

The exponent in \eqref{SR} exceeds the lower-bound exponent of \cite{PT} by $1/v-1/2$.

The dependence on the length of the testing family is related to a problem of Figiel, studied by Defant and Junge \cite{DefJ}: for fixed $r,s$, determine the growth required of a sequence $(k(m))$ of positive integers in order that
\[
 \pi_{r,s}(T)\le C\pi_{r,s}^{(k(m))}(T)
\]
for every operator $T$ of rank $m$, with $C$ independent of $m$ and $T$. Tomczak-Jaegermann \cite{TJ} proved that $m$ vectors suffice for the $2$-summing norm. Johnson and Schechtman \cite{JS} treated the $p$-summing norm for operators with $m$-dimensional domain, giving sufficient testing lengths, up to logarithmic factors, of order $m$ for $1<p<2$ and $m^{p/2}$ for $2<p<\infty$. Defant and Junge \cite{DefJ92} gave a quotient formula for the restricted summing norms. In \cite[Theorem 1]{DefJ} they proved that polynomial testing lengths suffice for $s<r$; at the exponents in \eqref{critical}, their estimate gives order $m^{u'/2}$. The estimate of Carl, Maurey and Puhl \cite{CMP} used in the proof of \cite[Theorem 4]{DefJ} shows that testing the identity on $\ell_2^m$ requires $k(m)\ge c m^{s_0/2}$, with $c>0$ depending also on the comparison constant. For operators with $m$-dimensional domain, \cite[Remark 2.5]{DefJ} gives the sufficient order $m^{s_0/2}(1+\log m)$. In contrast, for the canonical inclusions, every positive power of $m$ suffices.

For $2<s<u'$ define
\[
 \frac1{b(s)}=\min\left\{\frac1s-\frac1{u'},\frac{\theta_0}{s}\right\},
 \qquad \rho=\rho(s)=\left|\frac1s-\frac1{s_0}\right|.
\]
Thus $b(s_0)=r_0$, and $b(s)=s/\theta_0$ for $s\le s_0$, whereas $1/b(s)=1/s-1/u'$ for $s\ge s_0$. Choose $\epsilon>0$, depending only on $u,v$, so that $[s_0-\epsilon,s_0+\epsilon]\subset(2,u')$ and $r_0/2<b(s)<2r_0$ throughout this interval. We interpret $\rho^{-1}$ as infinity at $s=s_0$.

\begin{theoremB}
For all $m,n\in\N$,
\begin{equation}\label{A}
 \pi_{r_0,s_0}^{(n)}(I_{u,v}^{[m]})
 \asymp [\log(1+\min\{m,n\})]^\eta.
\end{equation}
Moreover, uniformly for $|s-s_0|\le\epsilon$, $s\le r\le b(s)$ and $n\in\N$,
\begin{equation}\label{below}
 \pi_{r,s}^{(n)}(I_{u,v})
 \asymp n^{1/r-1/b(s)}
 [\min\{\log(n+1),\rho(s)^{-1}\}]^\eta.
\end{equation}
There is a constant $C_0\ge1$, depending only on $u,v$, such that the same estimate holds for $I_{u,v}^{[m]}$ whenever $m\ge C_0n$.
\end{theoremB}

\begin{corollary}\label{figiel}
Let $k:\N\to\N$. There is a constant $C$, independent of $m$, such that
\[
 \pi_{r_0,s_0}(I_{u,v}^{[m]})
 \le C\pi_{r_0,s_0}^{(k(m))}(I_{u,v}^{[m]}) \qquad (m\in\N)
\]
if and only if there are $c,\delta>0$ such that $k(m)\ge cm^\delta$ for all $m\in\N$.
\end{corollary}

For example, $k(m)=\lceil m^\delta\rceil$ suffices for each $\delta>0$, with a comparison constant that may depend on $\delta$.

For $|s-s_0|\le\epsilon$ and $r\ge b(s)$ put
\[
 D(s,r)=\rho(s)+\frac1{b(s)}-\frac1r,
\]
with the convention $D(s_0,r_0)^{-1}=\infty$.

\begin{theoremC}
Uniformly for $|s-s_0|\le\epsilon$, $b(s)\le r\le2r_0$, and $m,n\in\N$,
\begin{equation}\label{C}
 \pi_{r,s}^{(n)}(I_{u,v}^{[m]})
 \asymp
 \left[\min\left\{\log(m+1),\log(n+1),D(s,r)^{-1}\right\}\right]^\eta.
\end{equation}
The comparison constants in Theorems A--C are independent of the scalar field.
\end{theoremC}

In particular, writing $d(r)=1/r_0-1/r$ for $r\ge r_0$ (with $d(r_0)^{-1}=\infty$), we have $D(s_0,r)=d(r)$ and
\begin{equation}\label{B}
 \pi_{r,s_0}^{(n)}(I_{u,v}^{[m]})
 \asymp [\min\{\log(m+1),\log(n+1),d(r)^{-1}\}]^\eta
 \qquad (r_0\le r\le2r_0).
\end{equation}
If $D(s,r)>0$, taking suprema in \eqref{C} gives
\begin{equation}\label{infinite}
 \pi_{r,s}(I_{u,v})\asymp D(s,r)^{-\eta}.
\end{equation}
For fixed $s=s_0$, this is of order $(r-r_0)^{-\eta}$ as $r\downarrow r_0$. The two inequalities $1/r\le1/s-1/u'$ and $1/r\le\theta_0/s$ defining the region of Theorem C are necessary for summability; we recall the simple tests giving necessity in Section~\ref{sec:boundary}.

The upper estimates come from a set form of the weak factorization of \cite[Lemma 6.1]{PT}. It supplies one measure on the coordinates simultaneously for all columns of a contraction. A dyadic decomposition yields the critical logarithm, while away from the critical point the dyadic sums become geometric. The lower estimates use a modification of the block construction of \cite[Lemma 2.1]{PT}; the signing estimate is due to Pellegrino and Teixeira \cite[Lemma 3.4]{PTG}, in their work on the conjectures of Adamczak, Prochno, Strzelecka and Strzelecki \cite{APSS}. The number of rows in our construction is at most a constant times the number of columns, and the $\ell_v$ norms of the columns are equal. Both facts are used in Theorem B.

\section{Proof of Theorem A}
For $s>1$, a family of $N$ vectors in $\ell_u^M$ is the family of columns of a linear map $T:\ell_{s'}^N\to\ell_u^M$. By duality its weak $s$-norm equals $\norm T$, the operator norm. Thus $\pi_{r,s}^{(N)}(I_{u,v}^{[M]})$ is the supremum of $(\sum_{i=1}^N\norm{Te_i}_v^r)^{1/r}$ over such contractions, where $e_i$ denotes a coordinate unit vector. We begin with an upper estimate which also applies at the boundary $r=b(s)$ of Theorem C.

\begin{lemma}\label{weights}
Let $1<u<a<\infty$, $1/R=1/u-1/a$, and let $T=(t_{ji}):\ell_a^N\to\ell_u^M$ be a contraction, where $M,N\in\N$. There are weights $w_j\ge0$, $1\le j\le M$, with $\sum_jw_j\le1$ such that for every column $i$ and every $E\subseteq\{1,\ldots,M\}$,
\begin{equation}\label{set}
 \left(\sum_{j\in E}|t_{ji}|^u\right)^{R/u}\le 2^{R/u-1}(R/u)\sum_{j\in E}w_j.
\end{equation}
\end{lemma}
\begin{proof}
Write $f_i(j)=|t_{ji}|$. Fix $z\in\ell_a^N$. For each row $j$ choose an index $i_j$ maximizing $|z_i|f_i(j)$. Conditional on the sign at $i_j$, the sum of the remaining signed terms has mean zero. Jensen's inequality, followed by averaging over that sign, gives
\[
 \sum_j\max_i|z_i|^uf_i(j)^u\le 2^{-N}\sum_{\varepsilon\in\{-1,1\}^N}\norm{T((\varepsilon_i z_i)_i)}_u^u\le\norm z_a^u.
\]
For any partition $(D_i)_{i=1}^N$ of the rows (empty parts are allowed), the diagonal operator from $\ell_a^N$ to $\ell_u^N$ with entries $(\sum_{j\in D_i}f_i(j)^u)^{1/u}$ thus has norm at most one. By H\"older's inequality and its equality case, the norm of a diagonal map $\ell_a^N\to\ell_u^N$ with diagonal $(d_i)$ is $(\sum_i|d_i|^{R})^{1/R}$. Thus
\[
 \sum_i\left(\sum_{j\in D_i}f_i(j)^u\right)^{R/u}\le1.
\]
Choose a partition maximizing this sum. Put $Q=R/u>1$, $A_i=\sum_{j\in D_i}f_i(j)^u$, and $w_j=A_i^{Q-1}f_i(j)^u$ for $j\in D_i$. Then $\sum_jw_j=\sum_i A_i^Q\le1$. Fix $i$. For $E$ disjoint from $D_i$, transfer $E$ to $D_i$ from the other parts. Writing $B=\sum_{j\in E}f_i(j)^u$ and $B_k=\sum_{j\in E\cap D_k}f_k(j)^u$, maximality and convexity give
\begin{align*}
 B^Q&\le(A_i+B)^Q-A_i^Q\\
 &\le\sum_{k\ne i}\bigl(A_k^Q-(A_k-B_k)^Q\bigr)\le Q\sum_{j\in E}w_j.
\end{align*}
For $E\subseteq D_i$ instead, $(\sum_{j\in E} f_i(j)^u)^Q\le A_i^{Q-1}\sum_{j\in E}f_i(j)^u=\sum_{j\in E}w_j$. Apply these two inequalities to $E\setminus D_i$ and $E\cap D_i$ and use $(x+y)^Q\le2^{Q-1}(x^Q+y^Q)$ for $x,y\ge0$. This proves \eqref{set} with constant $2^{Q-1}Q$.
\end{proof}

\begin{lemma}\label{boundary}
For $|s-s_0|\le\epsilon$ put $\rho=|1/s-1/s_0|$, with $\rho^{-1}=\infty$ if $s=s_0$. Then
\begin{equation}\label{dim-bound}
 \pi_{b(s),s}(I_{u,v}^{[M]})
 \lesssim [\min\{\log(M+1),\rho^{-1}\}]^\eta
 \qquad (M\in\N).
\end{equation}
\end{lemma}
\begin{proof}
Put $a=s'$ and let $R$ be given by $1/R=1/s-1/u'=1/u-1/a$. Write
\[
 \theta=\frac{s}{R}=1-\frac{s}{u'},\qquad
 \frac1q=\frac1u-\frac\theta2,\qquad
 \gamma=\frac1v-\frac\theta2>0.
\]
Here $1<u<a<2$ and $0<\theta<1$. In particular $q>u$, and $q=v$ when $s=s_0$. The parameters range over compact subsets of their respective open intervals. Fix a contraction $T:\ell_a^N\to\ell_u^M$ and choose the weights in Lemma~\ref{weights}. The constant there is bounded uniformly because $R/u$ stays in a compact subinterval of $(1,\infty)$.

Let $T^{\mathsf T}:\ell_{u'}^M\to\ell_s^N$ be its transpose, of norm at most one by duality under the bilinear coordinate pairing. Set $H_i=(\sum_jw_j^{2/u'}|t_{ji}|^2)^{1/2}$. Orthogonality of independent signs $\varepsilon_j$, Jensen's inequality (since $s>2$), and $\sum_jw_j\le1$ give
\begin{equation}\label{Hbound}
 \sum_i H_i^s\le\mathbb E\norm{T^{\mathsf T}((\varepsilon_jw_j^{1/u'})_j)}_s^s\le1.
\end{equation}

Fix a column, writing $f_j=|t_{ji}|$. Suppose $f_j\ge t>0$ on a set $F$ of $b$ indices. Among the $\lceil b/2\rceil$ indices of smallest weights in $F$, let $w$ be the largest weight. By \eqref{set}, $(b^{1/u}t)^R\lesssim bw$, so $w\gtrsim (b^{1/a}t)^R$. At least half the weights on $F$ are at least $w$. Consequently
\[
 \left(\sum_{j\in F}w_j^{2/u'}f_j^2\right)^{1/2}
 \gtrsim b^{1/2}t(b^{1/a}t)^{R/u'}.
\]
On raising to the power $\theta$, the exponent of $t$ is $\theta+s/u'=1$ and the exponent of $b$ is
\[
 \frac\theta2+\frac{s}{au'}=\frac\theta2+\frac{s-1}{u'}
 =\frac1u-\frac\theta2=\frac1q.
\]
Hence
\begin{equation}\label{block}
 b^{1/q}t\lesssim
 \left(\sum_{j\in F}w_j^{2/u'}f_j^2\right)^{\theta/2}.
\end{equation}
It holds also for $t=0$.

Rearrange the rows of this column, carrying the weights along, so that $f_1\ge\cdots\ge f_M$. Put $J=\lfloor\log_2 M\rfloor$, $F_0=\{1\}$ and $F_k=\{2^{k-1}+1,\ldots,2^k\}$ for $1\le k\le J$, and write $E_k=\sum_{j\in F_k}w_j^{2/u'}f_j^2$. Then $\sum_k E_k\le H_i^2$, and monotonicity gives
\begin{equation}\label{dyadic}
 \norm{Te_i}_v^v\le\sum_{k=0}^J 2^kf_{2^k}^v,
 \qquad
 2^kf_{2^k}^v\lesssim 2^{kv(1/v-1/q)}E_k^{v\theta/2}.
\end{equation}
The second inequality uses \eqref{block} and $2^k\le2|F_k|$.

If $s\ge s_0$, put $\lambda=(\theta_0-\theta)/2\ge0$. Then $1/v-1/q=-\lambda$, $\gamma=\eta+\lambda$ and $b(s)=R$. H\"older's inequality with conjugate exponents $2/(v\theta)$ and $1/(v\gamma)$ in \eqref{dyadic} gives
\[
 \norm{Te_i}_v\lesssim
 \left(\sum_{k=0}^J2^{-k\lambda/\gamma}\right)^\gamma H_i^\theta.
\]
At $\lambda=0$ the sum is $J+1$. For $\lambda>0$ it is bounded by $C\min\{J+1,\lambda^{-1}\}$. Since $\lambda=(s-s_0)/(2u')\asymp\rho$ and $\lambda^{-\lambda}$ is bounded for $0<\lambda<1$, we obtain
\[
 \norm{Te_i}_v\lesssim [\min\{J+1,\rho^{-1}\}]^\eta H_i^\theta.
\]
Taking the $\ell_R$ norm of the column norms and using $R\theta=s$ in \eqref{Hbound} proves \eqref{dim-bound} in this case.

If $s<s_0$, put $\lambda=(\theta-\theta_0)/2>0$. Now $1/v-1/q=\lambda$, $\gamma=\eta-\lambda$ and $b(s)=s/\theta_0$. If $H_i=0$, \eqref{block} shows the column is zero. Otherwise $0<H_i\le1$ by \eqref{Hbound}. Let $K=\lfloor\log_2(H_i^{-2})\rfloor$, so that $2^K\le H_i^{-2}<2^{K+1}$. Applying H\"older's inequality to the terms in \eqref{dyadic} with $k\le\min\{J,K\}$ gives
\begin{align*}
 \left(\sum_{k=0}^{\min\{J,K\}}2^kf_{2^k}^v\right)^{1/v}
 &\lesssim
 \left(\sum_{k=0}^{\min\{J,K\}}2^{k\lambda/\gamma}\right)^\gamma H_i^\theta\\
 &\lesssim
 [\min\{J+1,\lambda^{-1}\}]^\gamma 2^{K\lambda}H_i^\theta\\
 &\le [\min\{J+1,\lambda^{-1}\}]^\gamma H_i^{\theta_0}.
\end{align*}
For the second line sum the geometric series backwards from its largest index. For the last line use $2^{K\lambda}\le H_i^{-2\lambda}$.

For $k>K$ use the contraction estimate $\norm{Te_i}_u\le1$, which gives $f_{2^k}\le2^{-k/u}$. The corresponding sum in \eqref{dyadic} is bounded by $\sum_{k>K}2^{-kv\Delta}\lesssim 2^{-Kv\Delta}$. Its $v$th root is at most $C H_i^{2\Delta}=C H_i^{\theta_0}$. Since $\gamma\le\eta$, $\lambda\asymp\rho$ and $\lambda<1$, combining both parts gives
\[
 \norm{Te_i}_v\lesssim [\min\{J+1,\rho^{-1}\}]^\eta H_i^{\theta_0}.
\]
Taking the $\ell_{b(s)}$ norm and using $b(s)\theta_0=s$ in \eqref{Hbound} completes the proof, since $J+1\asymp\log(M+1)$.
\end{proof}

The upper estimate in Theorem A is the case $s=s_0$ of Lemma~\ref{boundary}. For the lower estimate we use the following construction; in addition to the required quotient, it gives control of the number of rows and equality of the column norms.

\begin{lemma}\label{witness}
Let $|s-s_0|\le\epsilon$, $a=s'$, and $N=4^J$ with $J\in\N$. Put
\[
 L=\min\{J,\lfloor\rho^{-1}\rfloor\},
\]
where $L=J$ if $\rho=0$. There are $M\lesssim N$ and a nonzero matrix $A:\ell_a^N\to\ell_u^M$ with equal $\ell_v$ norms of its columns such that
\begin{equation}\label{matrixwitness}
 N^{1/b(s)}\norm{Ae_1}_v\gtrsim L^\eta\norm A.
\end{equation}
The constants are uniform in $s,J$ and in the scalar field.
\end{lemma}
\begin{proof}
Put $1/R=1/u-1/a=1/s-1/u'$. For a nonnegative real $M\times N$ matrix $W=(w_{ji})$, let
\begin{align*}
 D_1(W)&=\sup_{\norm z_a\le1}\left(\sum_j\left(\sum_i w_{ji}^2|z_i|^2\right)^{u/2}\right)^{1/u},\\
 D_2(W)&=\sup_{\norm y_{u'}\le1}\left(\sum_i\left(\sum_j w_{ji}^2|y_j|^2\right)^{s/2}\right)^{1/s},
\end{align*}
where the suprema are over real vectors in $\R^N$ and $\R^M$, respectively. By \cite[Lemma 3.4]{PTG}, there exist signs $\varepsilon_{ji}\in\{-1,1\}$ such that
\begin{equation}\label{signing}
 \norm{(\varepsilon_{ji}w_{ji}):\ell_a^N(\R)\to\ell_u^M(\R)}
 \lesssim D_1(W)+D_2(W).
\end{equation}
Indeed, apply that lemma to independent Rademacher variables, which leave $D_2(W)$ unchanged. The constant in \cite[(3.10)]{PTG} is uniform here, since $a$ ranges over a compact subinterval of $(u,2)$ and the auxiliary exponent $(a+u)/2$ is separated from both $u$ and $a$.

We use $L$ consecutive levels, indexed by a set $\mathcal L$ given by
\[
 j_0=\begin{cases}
 0,&s\le s_0,\\
 2J-L-\lceil\log_2 L\rceil,&s>s_0,
 \end{cases}
 \qquad \mathcal L=\{j_0,\ldots,j_0+L-1\}.
\]
Since $1\le L\le J$, all these levels lie in $\{0,\ldots,2J-1\}$. For $l\in\mathcal L$, partition the columns into $g_l=2^l$ groups of cardinality $P_l=N/g_l$. For each group $G$ take a separate block of $S_l$ rows, with
\[
 h=L^{1/2-1/s},\qquad S_l=\lceil h^2P_l^{2/s}\rceil,
 \qquad t_l=g_l^{-1/R}S_l^{-1/u}.
\]
The rows in this block are equal to $t_l$ on $G$ and zero off $G$. The blocks at all levels are disjoint. With $\delta=1-2/s>0$ and $g_* = \max_{l\in\mathcal L}g_l$, the number of rows satisfies
\begin{equation}\label{rows}
 M=\sum_{l\in\mathcal L}g_lS_l
 \le 2L^\delta N^{2/s}\sum_{l\in\mathcal L}g_l^\delta
 \lesssim N(Lg_*/N)^\delta\lesssim N.
\end{equation}
For the last estimate, $g_*\le\sqrt N$ if $s\le s_0$, and $g_*\le N/(2L)$ otherwise; also $L\le J\le\sqrt N$.

To estimate $D_1(W)$, let $z\in\R^N$. Its contribution to $D_1(W)^u$ is
\[
 \sum_{l\in\mathcal L}2^{-lu/R}\sum_G\norm{z|_G}_2^u,
\]
where the inner sum runs over the groups at level $l$. Let $(z_j^*)$ be the decreasing rearrangement of the moduli of $z$. For $0\le k\le2J$, let $z^{(k)}$ be the restriction of $z$ to the coordinates of ranks $2^k$ through $\min(2^{k+1}-1,N)$, and set $Z_k=2^{k/a}z_{2^k}^*$. Monotonicity gives
\[
 \sum_{k=0}^{2J} Z_k^a\le3\norm z_a^a,
 \qquad \norm{z^{(k)}}_p\le2^{k(1/p-1/a)}Z_k\quad(p=u,2).
\]
The first estimate follows from $Z_k^a\le2\sum_{j=2^{k-1}}^{2^k-1}(z_j^*)^a$ for $k\ge1$. For any $w\in\R^N$,
\[
 \left(\sum_G\norm{w|_G}_2^u\right)^{1/u}
 \le \min\{\norm w_u,\,2^{l(1/u-1/2)}\norm w_2\}.
\]
Applying this to $z^{(k)}$ and multiplying by $2^{-l/R}$ gives
\[
 Z_k\min\{2^{-(l-k)/R},\,2^{-(k-l)(1/a-1/2)}\}
 \le Z_k2^{-c|k-l|},
\]
where $c>0$ may be chosen independently of $s$ since both $1/R$ and $1/a-1/2$ are bounded away from zero. The pieces $z^{(k)}$ have disjoint supports, so, since $u<2$, the $u$th power of the Euclidean norm of $z|_G$ is bounded by the sum of the corresponding $u$th powers for $z^{(k)}|_G$. Writing $d_k=\min_{l\in\mathcal L}|k-l|$, we obtain
\[
 \sum_{l\in\mathcal L}2^{-lu/R}\sum_G\norm{z|_G}_2^u
 \lesssim \sum_{k=0}^{2J} Z_k^u2^{-cu d_k}
 \lesssim L^{1-u/a}\norm z_a^u.
\]
The first inequality follows by summing the geometric tails in $l$. The second is H\"older's inequality: $d_k=0$ at exactly $L$ indices and at most two indices have any given positive distance from $\mathcal L$, so that $\sum_k 2^{-cu d_k a/(a-u)}\lesssim L$. Hence $D_1(W)\lesssim L^{1/R}$.

For $D_2(W)$, let $y_l$ be the restriction of $y\in\R^M$ to the rows of level $l$, and $y_{l,G}$ its restriction to the block of group $G$. Write $G_l(i)$ for the group containing $i$. Since $2<s<u'$, the contribution of level $l$ satisfies
\begin{align*}
 \norm{(t_l\norm{y_{l,G_l(i)}}_2)_i}_s
 &=t_lP_l^{1/s}\left(\sum_G\norm{y_{l,G}}_2^s\right)^{1/s}\\
 &\le t_lP_l^{1/s}S_l^{1/2-1/u'}g_l^{1/s-1/u'}\norm{y_l}_{u'}\\
 &\le h^{-1}\norm{y_l}_{u'}.
\end{align*}
Here $g_l^{1/s-1/u'}=g_l^{1/R}$, and $P_l^{1/s}S_l^{-1/2}\le h^{-1}$. By Minkowski's inequality in $\ell_{s/2}^N$ and H\"older's inequality,
\[
 \left\|\left(\sum_{l\in\mathcal L}t_l^2\norm{y_{l,G_l(i)}}_2^2\right)_i\right\|_{s/2}
 \le h^{-2}\sum_{l\in\mathcal L}\norm{y_l}_{u'}^2
 \le h^{-2}L^{1-2/u'}\norm y_{u'}^2.
\]
Thus $D_2(W)\le h^{-1}L^{1/2-1/u'}=L^{1/R}$. By \eqref{signing} some signed matrix $A$ has $\norm A\lesssim L^{1/R}$. The same real matrix works over $\mathbb C$, with an increase of its operator norm by at most two.

At level $l$ the $\ell_v$ norm of each column is
\[
 t_lS_l^{1/v}\asymp h^{-\theta_0}g_l^{-1/R}P_l^{-\theta_0/s},
\]
since $S_l\asymp h^2P_l^{2/s}$. Put $\zeta=\theta_0/s-1/R=(1-\theta_0)(1/s_0-1/s)$. If $s\le s_0$, then $b(s)=s/\theta_0$ and the last expression is comparable to $h^{-\theta_0}N^{-1/b(s)}g_l^{\zeta}$. If $s>s_0$, it is comparable to $h^{-\theta_0}N^{-1/b(s)}P_l^{-\zeta}$, since $b(s)=R$. The extra factor is bounded below by a positive constant independent of $s,J$: in the first case $1\le g_l\le2^L$, and in the second $1\le P_l\le 2^{L+\lceil\log_2 L\rceil}$, while $|\zeta|L\le1$. In both cases the extra factor is at most one. Consequently,
\[
 \norm{Ae_i}_v\asymp L^{1/v}h^{-\theta_0}N^{-1/b(s)}
 \qquad(1\le i\le N),
\]
and all column norms are equal. The quotient in \eqref{matrixwitness} is therefore at least a constant times
\[
 L^{1/v-\theta_0(1/2-1/s)-1/R}=L^{\eta+\zeta}\asymp L^\eta.
\]
The last comparison uses $|\zeta|\log L\le |\zeta|L\le1$. This proves the lemma.
\end{proof}

\begin{proof}[Proof of the lower estimate in Theorem A]
Choose $C_0\ge1$ so that the matrices of Lemma~\ref{witness} have $M\le C_0N$. For sufficiently large $m$ take $J=\lfloor\log_4(m/C_0)\rfloor$ and apply the lemma at $s=s_0$, when $L=J$. Extending the columns by zero to $\ell_u^m$ gives the lower bound $J^\eta\asymp (\log(m+1))^\eta$. For bounded $m$ use a single unit vector. This completes the proof of Theorem A.
\end{proof}

\section{Proof of Theorem B}
The bound in terms of the number of vectors is a consequence of Lemma~\ref{boundary} and coordinate truncation. In fact it holds throughout the boundary in Theorem C:
\begin{equation}\label{length-bound}
 \pi_{b(s),s}^{(n)}(I_{u,v})
 \lesssim [\min\{\log(n+1),\rho^{-1}\}]^\eta.
\end{equation}
To see this, take a family $x_1,\ldots,x_n\in\ell_u$ with $w_s(x_1,\ldots,x_n)\le1$. In particular $\norm{x_i}_u\le1$. Put
\[
 \tau=n^{-v/[b(s)(v-u)]},\qquad
 F=\{j\in\N:\max_{1\le i\le n}|x_i(j)|>\tau\}.
\]
Then $|F|\le n\tau^{-u}$. The coordinate projection $P_F$ onto $F$ satisfies
\[
 \norm{x_i-P_Fx_i}_v^v
 \le\tau^{v-u}\sum_{j\notin F}|x_i(j)|^u\le\tau^{v-u}.
\]
Thus the $\ell_{b(s)}$ norm of these discarded image norms is at most $n^{1/b(s)}\tau^{1-u/v}=1$. Since $w_s(P_Fx_1,\ldots,P_Fx_n)\le1$, Lemma~\ref{boundary}, applied to the coordinates in $F$, bounds the retained image norms by
\[
 C[\min\{\log(1+n\tau^{-u}),\rho^{-1}\}]^\eta.
\]
If $F$ is empty the retained term is zero. Since $b(s)$ is bounded away from zero, $\log(1+n\tau^{-u})\lesssim\log(n+1)$ uniformly. This proves \eqref{length-bound} by Minkowski's inequality; the additive constant is absorbed because $\log(n+1)\ge\log2$ and $\rho<1$.

\begin{proof}[Proof of Theorem B]
The upper bound in \eqref{A} follows from Lemma~\ref{boundary} and \eqref{length-bound} at $s=s_0$. For the lower bound use Lemma~\ref{witness}. Choose $C_0\ge1$ so that $M\le C_0N$ for all the matrices in that lemma. If $\min\{m,n\}$ is sufficiently large, take $J=\lfloor\log_4(\min\{m,n\}/C_0)\rfloor$ and apply the lemma at $s=s_0$. Extending the columns and padding the family with zeros gives the lower estimate because $L=J\asymp\log(1+\min\{m,n\})$. For bounded values of $\min\{m,n\}$ the single unit vector test suffices.

The upper estimate in \eqref{below} follows from H\"older's inequality and \eqref{length-bound}. For $n\ge4$, take $J=\lfloor\log_4 n\rfloor$, so $n/4<N\le n$ and $L\asymp\min\{\log(n+1),\rho^{-1}\}$. Apply Lemma~\ref{witness} at $s$. Its columns have equal $\ell_v$ norms, and the weak $s$-norm of the family of columns is $\norm A$. Thus
\[
 \pi_{r,s}^{(n)}(I_{u,v}^{[m]})
 \ge \frac{N^{1/r}\norm{Ae_1}_v}{\norm A}
 \gtrsim N^{1/r-1/b(s)}L^\eta
 \qquad (m\ge C_0n).
\]
Since $1/r-1/b(s)\ge0$ is bounded and $N>n/4$, this proves the lower estimate in finite and infinite dimension. For $n<4$ use a single unit vector; the right-hand side of \eqref{below} stays bounded.
\end{proof}

\begin{proof}[Proof of Corollary~\ref{figiel}]
By Theorems A and B, the asserted comparison is equivalent to boundedness of
\[
 \frac{\log(m+1)}{\log(1+\min\{m,k(m)\})}.
\]
If the ratio is at most $D\ge1$, then $k(m)+1\ge(m+1)^{1/D}$, which implies the claimed power lower bound after adjusting the constant for small $m$. The converse follows from $k(m)\ge cm^\delta$.
\end{proof}

\section{Proof of Theorem C}\label{sec:boundary}
We first record an elementary estimate for decreasing sequences. The uniformity in the exponents will be useful here.

\begin{lemma}\label{lem}
Fix $\alpha>0$ and $1<h_-<h_+<\infty$. Suppose that $h_-\le h\le h_+$, $h<r\le h_+$, and $a_1\ge\cdots\ge a_N\ge0$ satisfy, for some $A\ge0$,
\[
 \left(\sum_{i=1}^k a_i^h\right)^{1/h}\le A(\log(k+1))^\alpha
 \qquad(1\le k\le N).
\]
Then
\[
 \left(\sum_{i=1}^N a_i^r\right)^{1/r}
 \le C A(1/h-1/r)^{-\alpha},
\]
where $C$ depends only on $\alpha,h_-,h_+$.
\end{lemma}
\begin{proof}
If $A=0$ the sequence vanishes. Otherwise, by homogeneity assume $A=1$. Monotonicity gives
$a_k\le k^{-1/h}(\log(k+1))^\alpha\le C_1 k^{-1/(2h)}$, uniformly in $h$ on the given interval. Extend the sequence by zero after $N$, put $F(t)=\sum_{1\le k\le t}a_k^h$ for $t\ge1$, and set $z=(r-h)/(2h)>0$. Then $F(t)\le(\log(1+t))^{h\alpha}$ and $z$ is bounded above. By the integral formula for $k^{-z}$,
\begin{align*}
 \sum_{k=1}^N a_k^r
 &\le C_1^{r-h}\sum_{k=1}^N a_k^h k^{-z}
 = C_1^{r-h}z\int_1^\infty F(t)t^{-z-1}\,dt\\
 &\le C_1^{r-h}z\int_0^\infty (x+\log2)^{h\alpha}e^{-zx}\,dx
 \le C_2 C_1^{r-h} z^{-h\alpha}.
\end{align*}
For the last inequality substitute $y=zx$; the integral of $(y+z\log2)^{h\alpha}e^{-y}$ is uniformly bounded on the indicated parameter range. Since $z=r(1/h-1/r)/2$ and $0<1/h-1/r<1$, taking $r$th roots gives the assertion.
\end{proof}

\begin{proof}[Proof of Theorem C]
Write $\rho=|1/s-1/s_0|$, $d=1/b(s)-1/r\ge0$, so that $D(s,r)=\rho+d$. From Lemma~\ref{boundary} and \eqref{length-bound}, and monotonicity in the outer exponent,
\[
 \pi_{r,s}^{(n)}(I_{u,v}^{[m]})
 \lesssim [\min\{\log(m+1),\log(n+1),\rho^{-1}\}]^\eta.
\]
When $d>0$, let $(a_i)$ be the decreasing rearrangement of $(\norm{x_i}_v)$ for a family of $n$ vectors in $\ell_u$ of weak $s$-norm at most one. Apply \eqref{length-bound} to the $k$ vectors with largest image norms to get $(\sum_{i=1}^k a_i^{b(s)})^{1/b(s)}\lesssim(\log(k+1))^\eta$. Lemma~\ref{lem}, with $h=b(s)$ in a fixed compact interval and $r\le2r_0$, gives the additional upper bound $C d^{-\eta}$. Since $\max\{\rho,d\}\ge D(s,r)/2$, these estimates prove the upper bound in \eqref{C}, also when $d=0$.

For the lower bound let $\sigma=(1/r_0-1/r)_+ +(1/s-1/s_0)_+$, where $x_+=\max\{x,0\}$. For a family of $k\le n$ vectors, the $\ell_r$ norm of its image norms is at least $k^{-(1/r_0-1/r)_+}$ times their $\ell_{r_0}$ norm, and its weak $s$-norm is at most $k^{(1/s-1/s_0)_+}$ times its weak $s_0$-norm. Thus
\[
 \pi_{r,s}^{(n)}(I_{u,v}^{[m]})
 \ge k^{-\sigma}\pi_{r_0,s_0}^{(k)}(I_{u,v}^{[m]}).
\]
If $s\ge s_0$, then $\sigma=1/r_0-1/r=\rho+d$. If $s<s_0$, then $1/b(s)=1/r_0+\theta_0\rho$, so $\sigma=\rho+(d-\theta_0\rho)_+$. In either case $\sigma\le D(s,r)\le(1+\theta_0)\sigma$. If $D(s,r)=0$, the assertion is Theorem B. Otherwise choose
\[
 k=\min\{m,n,\lfloor\exp(D(s,r)^{-1})\rfloor\}.
\]
Then $k\ge1$, $k^{-\sigma}\ge e^{-1}$ and
$\log(k+1)\ge\min\{\log(m+1),\log(n+1),D(s,r)^{-1}\}$.
The lower estimate follows from \eqref{A}.
\end{proof}

Theorem C and the following tests identify the summing region near the critical point. For necessity of $1/r\le1/s-1/u'$, test the inclusion on $N$ coordinate unit vectors: their weak $s$-norm is $N^{1/s-1/u'}$ when $s<u'$. To see the necessity of $1/r\le\theta_0/s$, consider a constant modulus $M\times N$ matrix with all entries $M^{-1/u}$, where $M=\lceil N^{2/s}\rceil$. For $a=s'$, the two square-function quantities in \cite[Lemma 3.4]{PTG} (as in \eqref{signing}) satisfy $D_1\le1$ and $D_2\le N^{1/s}M^{-1/2}\le1$: indeed $D_1=\sup_{\norm z_a\le1}\norm z_2=1$, and $D_2=M^{-1/u}N^{1/s}M^{1/2-1/u'}=N^{1/s}M^{-1/2}$. Therefore some signing has norm at most a constant depending on $u,s$. Its column $\ell_v$ norms are $M^{-\Delta}\asymp_s N^{-2\Delta/s}$, giving $\pi_{r,s}^{(N)}(I_{u,v})\gtrsim_s N^{1/r-\theta_0/s}$. The same real matrices may be used over $\mathbb C$ with a factor at most two. This proves the necessity of the second inequality. At the common endpoint $(r_0,s_0)$ the divergence follows from Theorem A, and for the rest of the indicated region sufficiency follows from \eqref{infinite}.

\section{Consequences}
\begin{corollary}\label{effective-testing}
For the exponents of Theorem C and $m\in\N$, let $L(m,s,r)=\min\{\log(m+1),D(s,r)^{-1}\}$. Then uniformly in $m,n,s,r$,
\[
 \frac{\pi_{r,s}^{(n)}(I_{u,v}^{[m]})}{\pi_{r,s}(I_{u,v}^{[m]})}
 \asymp \left[\min\left\{1,\frac{\log(n+1)}{L(m,s,r)}\right\}\right]^\eta.
\]
Thus a choice of testing lengths $k(m,s,r)\in\N$ recovers the full norm up to a uniform factor if and only if there is $c>0$ such that $k(m,s,r)+1\ge\exp(cL(m,s,r))$ for all $(m,s,r)$.
\end{corollary}

\begin{proof}
Taking the supremum over $n$ in \eqref{C} gives $\pi_{r,s}(I_{u,v}^{[m]})\asymp L(m,s,r)^\eta$. Dividing \eqref{C} by this estimate gives the ratio and the criterion for $k$.
\end{proof}

For $r>r_0$, the corresponding assertion in infinite dimension is as follows.

\begin{corollary}
Let $k:(r_0,2r_0]\to\N$. As $r\downarrow r_0$, the restricted norm with $k(r)$ vectors is comparable to the full norm of $I_{u,v}$ uniformly in $r$ if and only if $\log(k(r)+1)\ge c/(r-r_0)$ for some $c>0$ and all $r$ sufficiently close to $r_0$.
\end{corollary}
\begin{proof}
Use coordinate truncation as in the introduction to take $m\to\infty$ in Corollary~\ref{effective-testing}. At $s=s_0$, the quantity $L(m,s_0,r)$ in Corollary~\ref{effective-testing} is eventually $d(r)^{-1}$, so the ratio is comparable to $[\min\{1,d(r)\log(n+1)\}]^\eta$. Since $d(r)=(r-r_0)/(rr_0)$, the stated criterion follows.
\end{proof}

\begin{corollary}\label{logarithmic-limit}
Fix $a,\beta>0$. For integers $m\ge3$, put
\[
 n_m=\left\lfloor\exp((\log m)^a)\right\rfloor,
 \qquad r_m=r_0+(\log m)^{-\beta}.
\]
Then, over either scalar field,
\[
 \lim_{m\to\infty}
 \frac{\log\pi_{r_m,s_0}^{(n_m)}(I_{u,v}^{[m]})}{\log\log m}
 =\eta\min\{1,a,\beta\}.
\]
\end{corollary}

\begin{proof}
For sufficiently large $m$ we have $r_m\le2r_0$. The three terms in the minimum in \eqref{B} are comparable to $\log m$, $(\log m)^a$, and $(\log m)^\beta$, respectively. For the last term, use $d(r_m)^{-1}=r_mr_0/(r_m-r_0)$. Taking logarithms in \eqref{B} gives $\eta\min\{1,a,\beta\}\log\log m+O(1)$ for the numerator, which proves the limit.
\end{proof}

In particular, if $0<a<\min\{1,\beta\}$, the restriction to $n_m$ vectors reduces the logarithmic exponent from $\eta$ to $a\eta$. More generally, let $s_m=s_0\pm(\log m)^{-c}$, where $c>0$, and let $r_m=b(s_m)+(\log m)^{-\beta}$. Then $D(s_m,r_m)\asymp(\log m)^{-\min\{\beta,c\}}$, and Theorem C gives the limit $\eta\min\{1,a,\beta,c\}$ for the corresponding quotient with $s_m$ in place of $s_0$.

For instance, for $u=4/3$ and $v=8/5$ we have $s_0=3$, $r_0=12$ and $\eta=1/2$. In this case \eqref{infinite} reads
\[
 \pi_{r,3}(I_{4/3,8/5})\asymp (r-12)^{-1/2}
 \qquad (12<r\le24).
\]
For $3\le r\le12$, \eqref{below} gives $\pi_{r,3}^{(n)}(I_{4/3,8/5})\asymp n^{1/r-1/12}\sqrt{\log(n+1)}$.

\subsection*{Use of generative AI}
ChatGPT (OpenAI) was used in the preparation of the expanded version of this manuscript, including the development and checking of estimates on both sides of the summing boundary, bibliographic searches and editorial revisions.

\end{document}